\documentclass[11pt,a4paper]{article}
\usepackage[a4paper,textwidth=152mm,textheight=230mm,centering]{geometry}
\usepackage[T1]{fontenc}
\usepackage{lmodern,amsmath,amssymb,amsthm,mathtools}
\usepackage{titlesec}
\usepackage[hidelinks]{hyperref}
\usepackage{microtype}
\newcommand{\secref}[1]{Section~\ref{#1}}
\newcommand{\subsecref}[1]{Subsection~\ref{#1}}
\titleformat{\subsection}[runin]{\normalfont\bfseries}{\thesubsection}{.5em}{}[.]
\titlespacing*{\subsection}{0pt}{1.6ex plus .4ex minus .2ex}{.6em}
\newtheorem{theorem}{Theorem}[section]
\newtheorem{maintheorem}{Theorem}

\newtheorem{proposition}[theorem]{Proposition}
\newtheorem{lemma}[theorem]{Lemma}
\newtheorem{corollary}[theorem]{Corollary}
\theoremstyle{definition}
\newtheorem{definition}[theorem]{Definition}
\theoremstyle{remark}
\newtheorem{remark}[theorem]{Remark}
\newcommand{\B}{\mathsf B}
\newcommand{\TB}{\mathfrak T_{\mathsf B}}
\newcommand{\G}{\mathfrak G}
\newcommand{\Hh}{\mathfrak H}
\newcommand{\F}{\mathsf F}
\newcommand{\Germ}{\operatorname{Germ}}
\newcommand{\src}{\mathsf{s}}
\newcommand{\ran}{\mathsf{r}}
\newcommand{\Pn}{\mathcal P}
\newcommand{\bn}{\mathcal B}
\hypersetup{pdftitle={A dichotomy for groupoids of bounded type},pdfauthor={Zheng Kuang}}
\title{A dichotomy for groupoids of bounded type}
\author{Zheng Kuang\thanks{\raggedright School of Mathematics, South China University of Technology, Guangzhou, China; Email: \href{mailto:kzkzkzz@scut.edu.cn}{kzkzkzz@scut.edu.cn}; ORCID: \href{https://orcid.org/0000-0001-6581-8207}{0000-0001-6581-8207}.}}
\date{}
\begin{document}
\maketitle
\begin{abstract}
We show that a minimal groupoid of bounded type is either expansive or equicontinuous. This extends the dichotomy of Downarowicz and Maass for minimal Cantor systems of finite topological rank to groupoids that need not be principal or Hausdorff.
\end{abstract}

\tableofcontents

\section{Introduction}\label{sec:intro}
The notion of \emph{bounded type} for homeomorphisms of path spaces of Bratteli diagrams was introduced in \cite{JNS16} in the study of amenability. In \cite{Kua25,Kua26}, the author used tile inflation processes describing groups and inverse semigroups of bounded type to study growth of groups. Here we study the dynamics of groupoids of bounded type. At each sufficiently large level of a Bratteli diagram, we join paths ending at the same vertex if a generating bisection replaces one prefix by the other on the corresponding cylinder. The connected components are the \emph{finite tiles}. The boundary of a tile consists of those paths whose cylinders are in the domain of some generator that does not act there by such a replacement. For minimal groupoids of bounded type, the number of finite tiles at each level and the cardinalities of their boundaries are uniformly bounded (see Lemma~\ref{lem:components}).

The actions of groups defined by bounded automata on the boundaries of regular rooted trees are \emph{equicontinuous}, since tree automorphisms permute the cylinders at each level. Actions defined by more general tile inflation processes need not preserve the cylinder partitions or have linear \emph{orbital graphs}. We ask whether a minimal groupoid of bounded type that is not equicontinuous must be \emph{expansive}.

Downarowicz and Maass proved in \cite{DM08} that a minimal Cantor system of finite topological rank is either expansive or conjugate to an odometer (equicontinuous). We prove the following result without assuming that the groupoid is principal or Hausdorff.

\begin{maintheorem}\label{thm:A}
Let $\G$ be a minimal, effective, compactly generated groupoid of bounded type on a Cantor space. Then $\G$ is either expansive or equicontinuous.
\end{maintheorem}

In fact, we only require \emph{bounded total activity} (condition~\eqref{eq:activity-partial}), that is, a uniform bound on the total number of boundary vertices at each level, without a bound on the number of edges between vertices at consecutive levels (incidence numbers). The two alternatives depend only on the groupoid.

By Theorem~\ref{thm:A} and Remark~\ref{rem:action}, a minimal action of a finitely generated group by homeomorphisms of bounded type on the space of infinite paths of a Bratteli diagram with uniformly bounded numbers of vertices per level is conjugate either to a subshift over a finite alphabet or to an inverse limit of transitive actions on finite sets. Consider the factors given by \emph{observations} of the orbits of points with respect to a refining sequence of finite clopen partitions generating the topology (see \subsecref{subsec:obs}). The action is equicontinuous if all these factors are finite, and expansive if one of the factor maps is injective. Theorem~\ref{thm:A} rules out the intermediate case in which some factors are infinite but none of the factor maps is injective.

To recover the theorem of Downarowicz and Maass, let $T$ be the Vershik map of a properly ordered Bratteli diagram $\B$ with at most $K$ vertices per level. Every \emph{prefix replacement} between paths ending at the same vertex is a restriction of a power of $T$, so the tail groupoid $\TB$ of $\B$ is an open subgroupoid of the transformation groupoid of $T$. Since $T$ and $T^{-1}$ act \emph{internally} on all nonmaximal and nonminimal prefixes, respectively, condition~\eqref{eq:activity-partial} holds with bound $2K$, even with unbounded incidence numbers. Theorem~\ref{thm:A} gives the desired dichotomy (see \subsecref{subsec:exp}), since a minimal equicontinuous Cantor $\mathbb Z$-system is an inverse limit of cyclic permutations of finite sets and hence an odometer.

We also show that $\G$ is expansive if the \emph{dimension group} of an associated Bratteli diagram is finitely generated as an abelian group, or if a \emph{finitely generated realization} of $\G$ is not residually finite. Thus we obtain expansivity without constructing a generating partition. In \secref{sec:consequences}, we use the first condition to show that the groupoids of germs of the actions with nonlinear orbital graphs constructed in \cite[Subsection 6.1]{Kua25} are expansive.

\subsection{Sketch of the method}\label{subsec:sketch}
In Lemma~\ref{lem:realize}, we construct a finitely generated subgroup $G$ of the \emph{topological full group} $\F(\G)$ of $\G$ such that the groupoid of germs of its action on $\G^{(0)}$ is isomorphic to $\G$. We first study \emph{proximal pairs}, i.e., pairs of points that can be brought arbitrarily close by applying the same group element. The \emph{depth} of a pair of distinct points is the largest level at which their observations coincide. Each distinct depth of a \emph{nontrivial proximal pair} gives a strict refinement of an equivalence relation on the atoms of a sufficiently fine partition which some generator does not map onto atoms. Since the number of such atoms is uniformly bounded, there are only finitely many depths of nontrivial proximal pairs. Consequently, sufficiently fine \emph{observation maps} are \emph{relatively distal}, i.e., their fibers contain no nontrivial proximal pairs.

Suppose that neither alternative holds. Sufficiently fine \emph{observation factors} are infinite, their factor maps are open by relative distality and minimality, and their fibers are infinite (otherwise the action would be expansive). Using the bound on the cardinalities of tile boundaries, we bound the number of points of an orbit in a fiber. We use this to choose a factor map inducing isomorphisms of \emph{graphs of germs}. Each graph of germs in the factor is then realized in infinitely many distinct $\G$-orbits disjoint from the \emph{persistent boundary points} of the generators. Since the same bound limits the number of such orbits whose graphs have at least three ends, every graph of germs in the factor has at most two ends. We show that the groupoid of germs of the factor is Hausdorff and obtain a graph with exactly two ends by moving the root to the boundaries of increasingly large finite sets and taking a limit.

Unlike in the case of minimal Cantor $\mathbb Z$-systems, there is no given linear order on the orbits. To apply the infection lemma of Downarowicz and Maass \cite{DM08} in the form given in \cite[Lemma 5.5]{BSTY19}, we choose a bi-infinite geodesic joining the two ends of this graph. Lifts to orbits disjoint from the persistent boundary points decompose the geodesic into segments of finite tiles. Since the factor map is relatively distal and separates the persistent boundary points associated with each generator, the sets of \emph{cutting points} for finitely many distinct lifts are pairwise disjoint at sufficiently deep levels. We choose the geodesic so that its segments are lexicographically least among shortest paths with the same endpoints, with respect to a fixed order on the labels. Each \emph{internal segment} is then determined by a finite tile and an ordered pair of its boundary vertices, so the number of possible segments at each level is uniformly bounded.

We apply the infection lemma first to the sequence recording where balls of a fixed radius separate the two ends. We record how the boundary vertices of each tile are connected outside the tile, which components contain rays representing the ends, and the symbols within a fixed distance of the boundary in the tile. Since the cardinalities of the boundaries are uniformly bounded, so is the number of possible words. By periodicity of the sequence and the fact that every graph of germs in the factor has at most two ends, every vertex of the chosen graph is within a bounded distance of the geodesic. We again use the tile boundaries to bound the number of words and apply the infection lemma to the sequence of labeled and colored neighborhoods along the geodesic. This gives a label- and color-preserving automorphism translating the geodesic. By expansivity of the factor, the corresponding orbit is finite, contradicting minimality.

\subsection{Organization of the paper}\label{subsec:organization}
Section~\ref{sec:prelim} contains the preliminaries. In Section~\ref{sec:prox}, we study proximal pairs for arbitrary refining sequences of finite clopen partitions. In Section~\ref{sec:ends}, we return to Bratteli diagrams and study the ends of graphs of germs. Section~\ref{sec:proof} completes the proof of Theorem~\ref{thm:A}, and Section~\ref{sec:consequences} gives its consequences.

\section{Groupoids of bounded type}\label{sec:prelim}

\subsection{Bratteli diagrams and finite tiles}\label{subsec:tiles}
Let $\G$ be an effective ample groupoid with unit space $\G^{(0)}=\mathcal{X}$, where $\mathcal{X}$ is a Cantor space. We allow $\G$ to be non-Hausdorff. Denote by $\src$ and $\ran$ its source and range maps, respectively. A compact-open bisection $F$ determines a homeomorphism from $\src(F)$ to $\ran(F)$, which we also denote by $F$. For $x\in\src(F)$, denote the corresponding arrow by $(F,x)$. By effectiveness, two such arrows with source $x$ coincide if and only if the corresponding local homeomorphisms have the same germ at $x$. The \emph{topological full group} $\F(\G)$ consists of the homeomorphisms of $\G^{(0)}$ induced by compact-open bisections with source and range equal to $\G^{(0)}$ (see \cite{Nek19}).

Let $\B$ be a Bratteli diagram (see \cite{Bra72}) whose space $\Omega(\B)$ of infinite paths is a Cantor space. We assume that there is a single initial vertex and that every vertex lies on an infinite path from it. Denote by $\Omega_n(\B,v)$ the set of paths from the initial vertex to $v\in V_n(\B)$, and by $\Omega_n(\B)$ the set of paths of length $n$. Thus
\[
 \Omega_n(\B)=\bigsqcup_{v\in V_n(\B)}\Omega_n(\B,v).
\]
For $p\in \Omega_n(\B)$, let $[p]$ be the \emph{cylinder} consisting of all infinite paths beginning with $p$. We use $\mathbf{r}(p)$ for the terminal vertex of $p$. If $p,q\in \Omega_n(\B,v)$, then the map
\[
 \tau_{q,p}:pz\longmapsto qz
\]
is a homeomorphism from $[p]$ onto $[q]$. The bisections given by these \emph{prefix replacements} generate the \emph{tail groupoid} $\TB$ of $\B$. Its increasing elementary subgroupoids consist of the replacements at the successive levels of the diagram.

Suppose that $\G^{(0)}$ is identified with $\Omega(\B)$ and that $\TB$ is an open subgroupoid of $\G$. Let $\mathcal S$ be a finite symmetric family of compact-open bisections generating $\G$. At all sufficiently large levels, the sources and ranges of the elements of $\mathcal S$ are unions of cylinders. We use such levels when working with partial homeomorphisms.

For $F\in\mathcal S$, a path $p\in \Omega_n(\B)$ with $[p]\subseteq\src(F)$ is \emph{internal} with respect to $F$ if the restriction of $F$ to $[p]$ is $\tau_{q,p}$ for some $q\in \Omega_n(\B,\mathbf{r}(p))$. Denote by $B_n(F)$ the set of paths $p\in \Omega_n(\B)$ with $[p]\subseteq\src(F)$ which are not internal with respect to $F$. For every $v\in V_n(\B)$, form the finite labeled graph $\mathcal{T}_{n,v}$ on $\Omega_n(\B,v)$ with an edge labeled by $F$ from $p$ to $q$ if $F|_{[p]}=\tau_{q,p}$. We call the connected components of these graphs the \emph{finite tiles} at level $n$. For a component $\mathcal{T}$ of $\mathcal{T}_{n,v}$, define
\[
 \partial \mathcal{T}=\mathcal{T}^{(0)}\cap\bigcup_{F\in\mathcal S}B_n(F),
\]
where $\mathcal{T}^{(0)}$ denotes the vertex set of $\mathcal{T}$. Write $\partial \mathcal{T}_{n,v}$ for the union of the \emph{boundaries} of its components. If $x\in[p]$, $Fx\in[q]$, and $p\in B_n(F)$, then $q\in B_n(F^{-1})$: otherwise $F^{-1}|_{[q]}=\tau_{p,q}$, which would imply $F|_{[p]}=\tau_{q,p}$.

\begin{definition}\label{def:bounded}
We say that a compactly generated effective ample groupoid $\G$ on a Cantor space is of \emph{bounded type} if it admits a presentation as above such that the cardinalities of $V_n(\B)$, of the edge sets at each level of $\B$, and of $\partial \mathcal{T}_{n,v}$ are uniformly bounded over $n$ and $v$.
\end{definition}

We require uniformly bounded numbers of vertices and edges at each level of the Bratteli diagram as in \cite[Definition 2.13]{Kua25}, rather than the linear repetitivity condition in \cite[Definition 3.1]{Kua26}. The definition in \cite[Definition 4.1]{JNS16} imposes neither of these bounds. Our proof requires only
\begin{equation}\label{eq:activity-partial}
 \sup_n\left|\bigcup_{F\in\mathcal S}B_n(F)\right|<\infty.
\end{equation}
We call \eqref{eq:activity-partial} \emph{bounded total activity}. It follows from Definition~\ref{def:bounded}.

For any compact-open bisection $F$, define $B_n(F)$ by the same rule at levels at which its source and range are unions of cylinders. Put
\[
 Z_n(F)=\bigcup_{p\in B_n(F)}[p],\qquad a_n(F)=|B_n(F)|.
\]
The restrictions of a prefix replacement to finer cylinders are prefix replacements. Thus the sets $Z_n(F)$ decrease, and
\begin{equation}\label{eq:singular}
 \Sigma(F):=\bigcap_n Z_n(F)=\{x\in\src(F):(F,x)\notin\TB\}.
\end{equation}
Indeed, a germ in $\TB$ is locally represented by a prefix replacement at a finite level, so its restriction to a sufficiently small cylinder is internal. We call the points of $\Sigma(F)$ the \emph{persistent boundary points} associated with $F$. If $a_n(F)$ is uniformly bounded, then $\Sigma(F)$ is finite: any finite collection of distinct points of $\Sigma(F)$ has distinct prefixes at some level. In particular, \eqref{eq:activity-partial} bounds the total number of persistent boundary points of the generating family.

For compact-open bisections $F,H$ and sufficiently large $n$,
\begin{equation}\label{eq:product}
 a_n(FH)\leq a_n(F)+a_n(H).
\end{equation}
To see this, suppose that a cylinder in the domain of $FH$ is internal with respect to $H$ and that its image is internal with respect to $F$. It is then internal with respect to $FH$. Distinct internal cylinders of $H$ have distinct images. The number of remaining cylinders is at most the right-hand side of \eqref{eq:product}. Restricting a bisection to a clopen set cannot increase its activity at levels at which that set is a union of cylinders. The activity of a finite union of bisections with pairwise disjoint sources and pairwise disjoint ranges is bounded by the sum of their activities at sufficiently large levels. In particular, the activity of every finite product of generators is uniformly bounded.

The products of the generating bisections and their clopen restrictions form a basis for the topology of $\G$. Every compact-open bisection can be written as a finite disjoint union of such restrictions, by compactness and a finite clopen partition of its source. Consequently, $a_n(F)$ is uniformly bounded for every fixed compact-open bisection $F$, and $\Sigma(F)$ is finite. In particular, bounded total activity relative to $\B$ is independent of the finite generating family. Also, $\G\setminus\TB$ is discrete, since each compact-open bisection contains only finitely many of its arrows.

\subsection{Realization by finitely generated groups}\label{subsec:realization}
We use finitely generated subgroups of the topological full group as auxiliary \emph{realizations} of $\G$. In the Hausdorff case, the existence of a finitely generated realization as in the following lemma follows from \cite[Lemma 4.9 and Proposition 4.10]{NO19} and compact generation. We include a proof that applies also to non-Hausdorff groupoids and preserves bounded total activity.

\begin{lemma}\label{lem:realize}
Let $\G$ be a minimal, effective, compactly generated ample groupoid on a Cantor space. Then there is a finitely generated group $G\leq\F(\G)$ such that
\[
 \Germ(G\curvearrowright \G^{(0)})\cong\G
\]
under the natural map. If $\G$ admits a presentation satisfying \eqref{eq:activity-partial}, then $G$ has a finite symmetric generating set satisfying the same condition relative to the given diagram (with a possibly different bound).
\end{lemma}
\begin{proof}
An arrow $\gamma$ with distinct source and range belongs to a compact-open bisection $F$ with $\src(F)\cap\ran(F)=\varnothing$. The full bisection
\[
 F\sqcup F^{-1}\sqcup\bigl(\G^{(0)}\setminus(\src(F)\cup\ran(F))\bigr)
\]
contains $\gamma$ and induces an involution. The last set in this union is regarded as a bisection of units.

If $\gamma$ has the same source and range $x$, then, by minimality, there exists an arrow $\beta:x\to z$ with $z\neq x$. Both $\beta$ and $\beta\gamma$ have distinct source and range. As $\gamma=\beta^{-1}(\beta\gamma)$, a product of two full bisections of the preceding form contains $\gamma$.

By compactness, finitely many full bisections constructed in this way cover the union of a finite generating family of compact-open bisections of $\G$. Their induced homeomorphisms generate a group $G$. The natural map from its groupoid of germs to $\G$ is injective by effectiveness and surjective because the full bisections cover the generating family.

If \eqref{eq:activity-partial} holds, then each of the finitely many full bisections and their inverses has uniformly bounded activity by the preceding observation. Thus the resulting symmetric generating set satisfies \eqref{eq:activity-partial}.
\end{proof}

For the proof of Theorem~\ref{thm:A}, we fix a finite symmetric generating set $S$ of a group $G$ obtained in Lemma~\ref{lem:realize}, and identify $\G$ with its groupoid of germs. In \secref{sec:prox}, we first work with a general action and then return to this realization. We assume that $\G$ is minimal and satisfies \eqref{eq:activity-partial}. The action of $G$ is then minimal. We use $S$ to define the finite tiles, and apply the preceding definitions of $B_n(g)$, $Z_n(g)$ and $\Sigma(g)$ to the full bisections given by $g\in G$. Put
\begin{equation}\label{eq:M}
 M=\sup_n\left|\bigcup_{s\in S} B_n(s)\right|.
\end{equation}

\subsection{Graphs of germs and infinite tiles}\label{subsec:graphs}
For $x\in \G^{(0)}$, let $\Gamma_x$ be the \emph{graph of germs} with vertex set
\[
 \G_x=\{\gamma\in\G:\src(\gamma)=x\}.
\]
For $s\in S$, there is an edge labeled by $s$ from $\gamma$ to $(s,\ran(\gamma))\gamma$. These graphs are connected and locally finite. We use the graph metric obtained by ignoring edge orientations, loops and multiple edges; for labeled paths we retain all the directed edges. The \emph{orbital graph} of $x$ has vertex set $Gx$ and edges from $z$ to $sz$ labeled by $s$. The range map sends $\Gamma_x$ onto this graph, but need not be injective.

Write $x=pz$ with $p\in \Omega_n(\B)$. The finite tile containing $p$ embeds in $\Gamma_x$ by sending a vertex $q$ to $(\tau_{q,p},x)$. Its internal paths are realized by words in $S$ on the corresponding cylinders. Internal edges persist on extending both prefixes by the same edge of $\B$. Thus the embedded finite tiles containing $x$ form an increasing sequence of finite connected subgraphs of $\Gamma_x$. Their union is the \emph{infinite tile} containing $x$ (which may be finite). We use the same notation for a finite tile and its embedded copy when the embedding is understood. When counting the finite tiles at a level, however, we count the components of the graphs on $\Omega_n(\B,v)$, not their embedded copies.

\begin{lemma}\label{lem:components}
Every finite tile contains a boundary vertex. Hence the number of finite tiles at each level is at most $M$, and the sum of the cardinalities of their boundaries is at most $M$.
\end{lemma}
\begin{proof}
If a finite tile had no boundary vertex, then every generator would preserve the tile by prefix replacements. Fixing a common continuation of its vertices, we would obtain a finite invariant subset of $\G^{(0)}$, contradicting minimality. The bounds follow from \eqref{eq:M}.
\end{proof}

Put
\[
 \Sigma=\bigcup_{s\in S}\Sigma(s),\qquad D=\sum_{s\in S}|\Sigma(s)|.
\]
Only finitely many $\G$-orbits meet $\Sigma$. If the orbit of $x$ is disjoint from $\Sigma$, then every generator germ along any path in $\Gamma_x$ belongs to $\TB$. By \eqref{eq:singular}, every finite path in $\Gamma_x$ is internal at a sufficiently deep level. It follows that the graph of germs at $x$ is exhausted by the finite tiles containing $x$. Since $\TB$ is principal, this graph is also isomorphic to the orbital graph at $x$.

In general, infinite tiles need not coincide with entire orbits of $\TB$, since the finite graphs on $\Omega_n(\B,v)$ may be disconnected.

\begin{remark}\label{rem:action}
For a minimal action of a finitely generated group on $\Omega(\B)$ with bounded total activity, the groupoid of germs need not contain $\TB$. Nevertheless, split each vertex $v$ at level $n$ into the finite tiles on $\Omega_n(\B,v)$. For every such tile $\mathcal{T}$ and edge $e$ from $v$, the prefixes $pe$ for $p\in \mathcal{T}^{(0)}$ lie in one finite tile, since internal edges persist. Put an edge from $\mathcal{T}$ to that tile. Paths in the new diagram correspond to the original prefixes, by induction on length. Its elementary subgroupoids are given by the prefix replacements within each finite tile, which are realized by internal words in the generators. Every internal prefix replacement of a generator remains internal in the new diagram, so \eqref{eq:activity-partial} still holds. The conclusion of Theorem~\ref{thm:A} therefore holds also for minimal actions of finitely generated groups by homeomorphisms of bounded type in the sense of \cite[Definition 4.1]{JNS16} on path spaces of Bratteli diagrams with uniformly bounded numbers of vertices per level. The bound in that definition is per vertex, so the bound on the number of vertices gives \eqref{eq:activity-partial}.
\end{remark}

For example, minimal actions of groups defined by bounded automata on the boundaries of regular rooted trees satisfy the hypotheses of Remark~\ref{rem:action}: a prefix is noninternal only if the section of some generator at that prefix is nontrivial. The theorem also applies to the minimal actions of groups of bounded type constructed in \cite[Sections 5 and 6]{Kua25}, including dihedral actions arising from irrational rotations and actions with nonlinear orbital graphs.

\subsection{Expansivity and equicontinuity}\label{subsec:exp}
We first define expansivity and equicontinuity in terms of bisections of a compactly generated ample groupoid $\G$ with Cantor unit space $\G^{(0)}$.

\begin{definition}[{equivalent to \cite[Definition 5.2]{Nek19}}]\label{def:expansivity}
A groupoid $\G$ is \emph{expansive} if there exists a finite family $\mathcal S$ of compact-open bisections such that
\[
 \bigcup_{n\geq 1}(\mathcal S\cup\mathcal S^{-1})^n
\]
is a basis for the topology of $\G$. Here $\mathcal S^{-1}$ is the family of inverses of the bisections in $\mathcal S$, and the powers denote families of products of bisections.
\end{definition}

\begin{definition}\label{def:equicontinuity}
A groupoid $\G$ is \emph{equicontinuous} if it admits a finite symmetric generating family $\mathcal S$ of compact-open bisections with the following property. Every finite clopen partition of $\G^{(0)}$ has a finite clopen refinement $\mathcal Q$ such that, for every $F\in\mathcal S$, the sets $\src(F)$ and $\ran(F)$ are unions of atoms of $\mathcal Q$, and $F(U)$ is an atom of $\mathcal Q$ whenever $U\in\mathcal Q$ is contained in $\src(F)$.
\end{definition}

For the general notion of equicontinuity of pseudogroups, see \cite{AC09}. Choose a refining sequence of finite clopen partitions generating the topology, each satisfying the condition in Definition~\ref{def:equicontinuity} for the same symmetric generating family $\mathcal S$. The associated compatible ultrametric on $\G^{(0)}$ makes each $F\in\mathcal S$ a partial isometry, since both $F$ and $F^{-1}$ map atoms contained in their sources onto atoms at every level.

\begin{lemma}\label{lem:intrinsic}
The property in Definition~\ref{def:equicontinuity} is independent of the choice of the finite symmetric generating family.
\end{lemma}
\begin{proof}
Let $\mathcal S$ be a generating family satisfying the condition in Definition~\ref{def:equicontinuity}, and let $\mathcal S'$ be another finite symmetric generating family of compact-open bisections. For each $F\in\mathcal S'$, express $F$ as a finite disjoint union of restrictions of products of elements of $\mathcal S$ to clopen subsets of $\src(F)$, as in \subsecref{subsec:tiles}.

Given a finite clopen partition $\Pn$ of $\G^{(0)}$, first refine it so that all the domains of these restrictions and all the ranges of the elements of $\mathcal S'$ are unions of atoms. Then take a refinement $\mathcal Q$ as in Definition~\ref{def:equicontinuity} for $\mathcal S$. By induction on length, the source and range of every product of elements of $\mathcal S$ are unions of atoms of $\mathcal Q$, and the product maps each atom contained in its source onto an atom of $\mathcal Q$. By construction, the same holds for each $F\in\mathcal S'$, and its source and range are unions of atoms of $\mathcal Q$.
\end{proof}

Let $G$ be a finitely generated group acting by homeomorphisms on a Cantor space $\mathcal{X}$. Two points $x,y\in \mathcal{X}$ have the \emph{same observations} with respect to a finite clopen partition $\Pn$ if $gx$ and $gy$ belong to the same atom of $\Pn$ for every $g\in G$. The action is \emph{expansive} if there is such a partition for which any two points with the same observations are equal. The action is \emph{equicontinuous} if every finite clopen partition admits a finite $G$-invariant clopen refinement. These conditions agree with the usual metric definitions. For equicontinuity, the equivalence relation given by equality of observations with respect to a finite clopen partition has clopen classes if the action is equicontinuous, and compactness gives a finite invariant refinement. Conversely, invariant clopen partitions with arbitrarily small atoms give equicontinuity.

By \cite[Proposition 5.5]{Nek19}, expansivity of the action, expansivity of its transformation groupoid, and expansivity of its groupoid of germs are equivalent. We have the corresponding statement for equicontinuity.

\begin{lemma}\label{lem:equicont-action}
Let $G$ be a finitely generated group acting by homeomorphisms on a Cantor space $\mathcal{X}$. The following three conditions are equivalent: equicontinuity of the action, equicontinuity of its transformation groupoid, and equicontinuity of its groupoid of germs.
\end{lemma}
\begin{proof}
Let $S$ be a finite symmetric generating set of $G$. In either groupoid, the full bisections given by the elements of $S$ form a finite symmetric generating family (with the unit bisection adjoined if necessary). If the action is equicontinuous, then every finite clopen partition admits a finite invariant clopen refinement, so this family satisfies Definition~\ref{def:equicontinuity}. Conversely, if either groupoid is equicontinuous, then we can apply Lemma~\ref{lem:intrinsic} to this family. The resulting refinements are $G$-invariant, since the bisections are full and generate the action.
\end{proof}

In particular, for $\G$ as in Lemma~\ref{lem:realize}, expansivity and equicontinuity of $\G$ are equivalent to the corresponding properties of the action of any finitely generated realization $G\leq\F(\G)$. Equicontinuity of the entire topological full group is not required.

\subsection{Observation factors}\label{subsec:obs}
For every $n$, let $\pi_n:\G^{(0)}\to \Omega_n(\B)$ take an infinite path to its prefix of length $n$. In general, the action of $G$ on $\Omega(\mathsf{B})$ does not induce an action on $\Omega_n(\mathsf{B})$. Hence, we define the \emph{observation maps}
\[
 c_n:\G^{(0)}\longrightarrow \Omega_n(\B)^G,\qquad c_n(x)(g)=\pi_n(gx).
\]
This is the classical coding map associated with the partition
into cylinders of length $n$ (see, for instance, \cite[Proposition~5.5]{Nek19}). The action of $G$ on $\Omega_n(\B)^G$ is given by $(h\cdot f)(g)=f(gh)$, so $c_n$ is equivariant. The \emph{observation factors} are $\mathcal{X}_n=c_n(\G^{(0)})$. The space $\mathcal{X}_n$ is a compact zero-dimensional $G$-space whose partition by evaluation at the identity of $G$ is expansive. The action on $\mathcal{X}_n$ is minimal if the action on $\G^{(0)}$ is minimal.

Write
\[
 E_n=\{(x,y)\in (\G^{(0)})^2:c_n(x)=c_n(y)\},\qquad
 K_n=\{(x,y)\in (\G^{(0)})^2:\pi_n(x)=\pi_n(y)\}.
\]
Then $E_n$ is the largest $G$-invariant equivalence relation contained in $K_n$. The relations $E_n$ decrease, and $\bigcap_n E_n=\Delta_{\G^{(0)}}$, where $\Delta_{\G^{(0)}}$ is the diagonal of $(\G^{(0)})^2$. For $i\leq n$, the factor map from $\mathcal{X}_n$ to $\mathcal{X}_i$ is obtained by truncating each prefix to length $i$.

The action is expansive if and only if $E_n=\Delta_{\G^{(0)}}$ for some $n$. Since $\mathcal{X}_n$ is finite exactly when the level-$n$ cylinder partition admits a finite invariant refinement, the action is equicontinuous if and only if every $\mathcal{X}_n$ is finite. Since $\G^{(0)}$ is infinite, the two conditions are mutually exclusive.

\section{Proximal pairs}\label{sec:prox}
In this section, we work with an arbitrary finitely generated group $G$ acting by homeomorphisms on a compact zero-dimensional metrizable space $\mathcal{X}$, with a finite symmetric generating set $S$. Let $(\Pn_n)_{n\geq0}$ be a refining sequence of finite clopen partitions generating the topology of $\mathcal{X}$. We may assume that $\Pn_0=\{\mathcal{X}\}$. Define the observation maps $c_n:\mathcal{X}\to \mathcal{X}_n$ and the equivalence relations $E_n$ and $K_n$ as in \subsecref{subsec:obs}, using the atoms of $\Pn_n$ in place of the prefixes. Put
\[
 B_n^0(s)=\{A\in\Pn_n:s(A)\notin\Pn_n\},\qquad
 \bn_n^0=\bigcup_{s\in S}B_n^0(s).
\]
Assume that
\begin{equation}\label{eq:M0}
 M_0=\sup_n|\bn_n^0|<\infty.
\end{equation}
For the cylinder partitions of \secref{sec:prelim}, every internal prefix replacement maps a cylinder onto a cylinder, so $M_0\leq M$.

We will show that a proximal pair of distinct points of depth $i$ forces a strict refinement of an equivalence relation on $\bn_n^0$ when passing from $i$ to $i+1$, for every $n>i$. Here depth is the largest level at which the two points have the same observations. Since $|\bn_n^0|\leq M_0$, counting these strict refinements gives a bound on the number of distinct depths of proximal pairs. To compare the relations $E_i$ and $E_{i+1}$ on the points of $\mathcal{X}$, we first construct equivalence relations on the atoms of $\Pn_n$.

\subsection{Saturated partitions}\label{subsec:saturated}
Let $i\leq n$. Define an equivalence relation $\theta_{i,n}$ on $\Pn_n$ generated by the pairs $(A,A')$ satisfying
\[
 c_i(A)\cap c_i(A')\neq\varnothing.
\]
For a class $C$ of $\theta_{i,n}$, put $U_C=\bigsqcup_{A\in C}A$. These sets form a finite clopen partition $\mathcal Q_{i,n}$ of $\mathcal{X}$. Every atom of $\mathcal Q_{i,n}$ is a union of fibers of $c_i$: if a fiber meets $U_C$, then every atom of $\Pn_n$ meeting the fiber is in $C$. Moreover, $\mathcal Q_{i,n}$ refines $\Pn_i$, since atoms $A,A'\in\Pn_n$ with $c_i(A)\cap c_i(A')\neq\varnothing$ are contained in the same atom of $\Pn_i$.

Denote by $R_{i,n}$ the equivalence relation given by membership in the same atom of $\mathcal Q_{i,n}$. We have
\begin{equation}\label{eq:saturated}
 E_i\subseteq R_{i,n}\subseteq K_i,
 \qquad \theta_{i+1,n}\subseteq\theta_{i,n}\quad(i<n).
\end{equation}

\begin{lemma}\label{lem:saturated-good}
Let $s\in S$, and let $U_C$ be an atom of $\mathcal Q_{i,n}$. If $C\cap B_n^0(s)=\varnothing$, then $s(U_C)$ is an atom of $\mathcal Q_{i,n}$.
\end{lemma}
\begin{proof}
The images under $s$ of the atoms in $C$ are atoms of $\Pn_n$. By equivariance, if $A,A'\in C$ and $c_i(A)\cap c_i(A')\neq\varnothing$, then $c_i(s(A))\cap c_i(s(A'))\neq\varnothing$. Hence the atoms $s(A)$ for $A\in C$ belong to a single class of $\theta_{i,n}$. Since $s(U_C)$ is a union of fibers of $c_i$, no atom of $\Pn_n$ disjoint from $s(U_C)$ has its $c_i$-image intersect the $c_i$-image of an atom contained in $s(U_C)$. Thus the atoms $s(A)$ for $A\in C$ form an entire class.
\end{proof}

In particular, if $s(U_C)$ meets at least two distinct atoms of $\mathcal Q_{i,n}$, then the class of each such atom contains an element of $B_n^0(s^{-1})$. Otherwise, applying Lemma~\ref{lem:saturated-good} to $s^{-1}$ would show that the inverse image of one of the intersected atoms is an entire atom of $\mathcal Q_{i,n}$, and hence equals $U_C$, a contradiction.

\subsection{Refinements of equivalence relations}\label{subsec:boundaryref}
\begin{proposition}\label{prop:boundaryref}
Suppose that $i<n$ and
\begin{equation}\label{eq:sameboundary}
 \theta_{i+1,n}|_{\bn_n^0}=\theta_{i,n}|_{\bn_n^0}.
\end{equation}
Then $E_{i+1}=E_i\cap R_{i+1,n}$. In particular,
\begin{equation}\label{eq:relative}
 E_i\cap K_n\subseteq E_{i+1}.
\end{equation}
\end{proposition}
\begin{proof}
Put $R=E_i\cap R_{i+1,n}$. By \eqref{eq:saturated}, $E_{i+1}\subseteq R\subseteq K_{i+1}$. We claim that $R$ is $G$-invariant.

Let $(x,y)\in R$ and $s\in S$. The points $x,y$ belong to the same atom of $\mathcal Q_{i+1,n}$. Suppose that $sx,sy$ belong to distinct atoms $U_C,U_{C'}$ of $\mathcal Q_{i+1,n}$. By Lemma~\ref{lem:saturated-good} and the observation following it, there exist
\[
 A\in C\cap B_n^0(s^{-1}),\qquad A'\in C'\cap B_n^0(s^{-1}).
\]
Since $E_i$ is invariant, $(sx,sy)\in E_i$, so $sx,sy$ belong to the same atom of $\mathcal Q_{i,n}$. As $\theta_{i+1,n}\subseteq\theta_{i,n}$, we have $A\mathrel{\theta_{i,n}}A'$. By \eqref{eq:sameboundary}, $A\mathrel{\theta_{i+1,n}}A'$, contradicting $C\neq C'$. Consequently, $(sx,sy)\in R_{i+1,n}$, and hence $(sx,sy)\in R$.

Since $R$ is invariant and $E_{i+1}$ is the largest invariant equivalence relation contained in $K_{i+1}$, we obtain $R=E_{i+1}$. Finally, $K_n\subseteq R_{i+1,n}$ gives \eqref{eq:relative}.
\end{proof}

\subsection{Proximal pairs}\label{subsec:proximal}
A pair $(x,y)\in \mathcal{X}^2$ is \emph{proximal} if the closure of its orbit under the diagonal action of $G$ on $\mathcal{X}^2$ intersects the diagonal (see \cite[Definition 4.5]{EE14}). Equivalently, $\inf_{g\in G}d(gx,gy)=0$ for any compatible metric $d$. We call a proximal pair \emph{nontrivial} if $x\neq y$. For distinct points $x,y$, define their \emph{depth} to be the largest integer $i$ with $(x,y)\in E_i$. This integer is finite, since $\bigcap_i E_i=\Delta_{\mathcal{X}}$. A factor map is \emph{relatively distal} if every proximal pair contained in one of its fibers consists of equal points.

\begin{proposition}\label{prop:depth}
The number of distinct depths of nontrivial proximal pairs is at most $\max\{M_0-1,0\}$. Consequently, the factor map $c_n:\mathcal{X}\to \mathcal{X}_n$ is relatively distal for all sufficiently large $n$.
\end{proposition}
\begin{proof}
Suppose that $i$ is the depth of a proximal pair $(x,y)$. For every $n>i$, proximality gives $g\in G$ such that $gx,gy$ belong to the same atom of $\Pn_n$. Invariance of the observation relations implies
\[
 (gx,gy)\in (E_i\cap K_n)\setminus E_{i+1}.
\]
By Proposition~\ref{prop:boundaryref},
\begin{equation}\label{eq:strict}
 \theta_{i+1,n}|_{\bn_n^0}\subsetneq\theta_{i,n}|_{\bn_n^0}.
\end{equation}
Suppose that $i_1<\cdots<i_l$ are distinct depths of proximal pairs. Choose $n>i_l$. By \eqref{eq:saturated} and \eqref{eq:strict}, the decreasing sequence
\[
 \theta_{0,n}|_{\bn_n^0}\supseteq\cdots\supseteq\theta_{n,n}|_{\bn_n^0}
\]
contains at least $l$ strict inclusions. Each strict inclusion increases the number of classes of an equivalence relation on the fixed set $\bn_n^0$ by at least one. Thus $l\leq\max\{|\bn_n^0|-1,0\}\leq\max\{M_0-1,0\}$. The same bound holds for any finite collection of distinct depths. Choosing $n$ larger than all such depths proves the second assertion.
\end{proof}

Returning to the cylinder partitions of \secref{sec:prelim}, we obtain the following consequence.

\begin{corollary}\label{cor:distal}
Suppose that $\G$ is minimal, satisfies \eqref{eq:activity-partial}, and is not equicontinuous. Then $\mathcal{X}_n$ is infinite and $c_n:\G^{(0)}\to \mathcal{X}_n$ is relatively distal for all sufficiently large $n$.
\end{corollary}
\begin{proof}
Since the action is not equicontinuous, some observation factor is infinite. Hence all subsequent observation factors are infinite. The relative distality follows from Proposition~\ref{prop:depth} and the bound $M_0\leq M$.
\end{proof}

\section{Ends of graphs of germs}\label{sec:ends}
We return to the setting of \secref{sec:prelim}. Throughout this section, we assume that $\G$ is neither expansive nor equicontinuous.

We will choose an observation factor with infinite fibers such that the graph of germs at any point of the factor is isomorphic to the graph of germs at every point of its fiber. The fibers will meet infinitely many distinct $\G$-orbits. We will then use the bound on the number of orbits whose graphs of germs have at least three ends to show that every graph of germs of the factor has at most two ends.

\subsection{Relatively distal extensions}\label{subsec:distal}
By Corollary~\ref{cor:distal}, for all sufficiently large $n$, the observation factor $\mathcal{X}_n$ is infinite and $c_n:\G^{(0)}\to \mathcal{X}_n$ is relatively distal. Such extensions of minimal systems are open, by \cite[Proposition 7.23(b)]{EE14}.

\begin{lemma}\label{lem:infinite-fibers}
For every sufficiently large $n$, all fibers of $c_n$ are infinite.
\end{lemma}
\begin{proof}
For an open factor map, the cardinality of a fiber is lower semicontinuous: for every positive integer $k$, the set of points with at least $k$ preimages is open. These sets are invariant. By minimality of the factor, if one fiber is finite, then all fibers have the same finite cardinality.

An open continuous surjection between compact zero-dimensional spaces with constant finite fiber cardinality is a finite covering. Indeed, choose disjoint clopen neighborhoods of the points of a fiber. Openness and compactness allow us to choose a clopen neighborhood of the corresponding image such that every fiber over this neighborhood is contained in their union and intersects each of them. Constancy of cardinality makes these intersections singletons. This gives the required local trivializations.

Consequently, if $c_n$ has a finite fiber, then there is a finite clopen partition of $\G^{(0)}$ such that $c_n$ is injective on each atom. A common refinement of this partition and the pullback of an expansive partition of $\mathcal{X}_n$ is expansive for $G\curvearrowright \G^{(0)}$. This contradicts our assumption.
\end{proof}

\begin{lemma}\label{lem:orbitfiber}
Let $c:\G^{(0)}\to \mathcal{Y}$ be a factor map onto an infinite compact $G$-space. Then
\begin{equation}\label{eq:orbitfiber}
 |Gx\cap c^{-1}(y)|\leq (D+1)M
\end{equation}
for every $x\in \G^{(0)}$ and $y\in \mathcal{Y}$.
\end{lemma}
\begin{proof}
Consider the orbital graph at $x$. Remove the edges labeled by $s\in S$ whose initial vertex belongs to $\Sigma(s)$. There are at most $D$ such directed edges. After forgetting orientations, the remaining graph has at most $D+1$ connected components. Since the generating set is symmetric and $\TB$ is a subgroupoid, an edge is removed if and only if its inverse edge is removed.

By \eqref{eq:singular}, every finite path in a remaining component is internal at a sufficiently deep level. Thus the components are the unions of nested finite tiles in the orbital graph.

Let $x_1,\ldots,x_l$ be distinct points in one component with $c(x_i)=y$ for all $i$. Choose a finite tile $\mathcal{T}$ containing them. The orbital graph at $y$ is infinite, since $\mathcal{Y}$ is infinite and minimal. Hence it contains a simple ray
\[
 y=y_0\xrightarrow{s_1}y_1\xrightarrow{s_2}y_2\xrightarrow{s_3}\cdots.
\]
Lift the ray from each $x_i$ using the same words. The lifted rays are pairwise disjoint, since equality of two vertices would give equality of their projections, hence equality of their indices along the ray, and then equality of their initial points. Each ray leaves $\mathcal{T}$ through a boundary vertex. These vertices are distinct, so $l\leq |\partial \mathcal{T}|\leq M$. Summing over the at most $D+1$ components gives \eqref{eq:orbitfiber}.
\end{proof}

\subsection{Graphs of germs of observation factors}\label{subsec:germfactor}
Fix $x_0\in \G^{(0)}$. Choose $m$ such that, for every $n\geq m$, $\mathcal{X}_n$ is infinite and $c_n$ is relatively distal and open and has infinite fibers. By Lemma~\ref{lem:orbitfiber}, the set
\[
 Gx_0\cap c_m^{-1}(c_m(x_0))
\]
is finite. Since the observation maps separate points, there exists $j\geq m$ such that this set intersects $c_j^{-1}(c_j(x_0))$ only at $x_0$. By equivariance, $c_j$ is injective on the entire orbit of $x_0$. Increasing $j$ if necessary, we assume also that $c_j$ separates distinct points in each $\Sigma(s)$, for $s\in S$.

Fix $c=c_j$ and $\mathcal{Y}=\mathcal{X}_j$ throughout the rest of the proof, and denote by $\Hh$ the groupoid of germs of the action on $\mathcal{Y}$, so that $\Hh^{(0)}=\mathcal{Y}$.

\begin{lemma}\label{lem:unique}
For all $g,h\in G$ and all $x\in \G^{(0)}$,
\begin{equation}\label{eq:unique}
 (g,x)=(h,x)\quad\Longleftrightarrow\quad(g,c(x))=(h,c(x)).
\end{equation}
\end{lemma}
\begin{proof}
If $g,h$ agree on a neighborhood $U$ of $x$, then they agree on $c(U)$ by equivariance. Since $c$ is open, this proves the forward implication.

Conversely, if $g,h$ agree on a neighborhood $V$ of $c(x)$, then $c(gz)=c(hz)$ for every $z\in Gx_0\cap c^{-1}(V)$. Injectivity of $c$ on $Gx_0$ implies that $gz=hz$ for every such $z$. The orbit $Gx_0$ is dense by minimality, so $g,h$ agree on $c^{-1}(V)$. This proves the reverse implication.
\end{proof}

Consequently, for every $x\in \G^{(0)}$, the map
\begin{equation}\label{eq:graphiso}
 (g,x)\longmapsto(g,c(x))
\end{equation}
is a bijection between the source fibers $\G_x$ and $\Hh_{c(x)}$. Since it respects left multiplication by generator germs, it is an isomorphism of the corresponding rooted labeled graphs.

\begin{lemma}\label{lem:Hausdorff}
The groupoids $\G$ and $\Hh$ are Hausdorff.
\end{lemma}
\begin{proof}
Suppose that $\Hh$ is not Hausdorff. Then there exist $g\in G$ and $y\in \mathcal{Y}$ such that
\[
 (g,y)\neq 1_y,\qquad y\in\overline{\{z:(g,z)=1_z\}}.
\]
Indeed, distinct inseparable germs must have the same source and range. Taking their quotient in local bisection coordinates gives a nontrivial germ accumulated by unit germs.

Let $x\in c^{-1}(y)$. Since $c$ is open, there is a sequence $x_k\to x$ with $(g,c(x_k))=1_{c(x_k)}$. By \eqref{eq:unique}, $(g,x_k)=1_{x_k}$ for all $k$, so $gx=x$ by continuity. On the other hand, $(g,x)\neq 1_x$, again by \eqref{eq:unique}. Since $\TB$ is principal, $(g,x)\notin\TB$. Hence $c^{-1}(y)\subseteq\Sigma(g)$. The latter set is finite, contradicting Lemma~\ref{lem:infinite-fibers}.

It follows that $\Hh$ is Hausdorff. By \eqref{eq:unique}, the set $\{x:(g,x)=(h,x)\}$ of points at which the germs of $g$ and $h$ coincide is the inverse image under $c$ of a closed set in $\mathcal{Y}$, and hence is closed. The closedness of these sets for all $g,h\in G$ implies that $\G$ is Hausdorff, since restrictions of words give a basis of bisections.
\end{proof}

In a Hausdorff groupoid of germs, the set of points at which the germs of two words coincide is clopen. Consequently, for each fixed integer $R\geq0$, the isomorphism type of the rooted labeled ball of radius $R$ in a graph of germs is locally constant as a function of the root point. The vertices and all edges of this ball are determined by which words of length at most $R+1$ have equal germs at the root. In particular, convergence of unit points implies convergence of their rooted labeled graphs in the local topology. Right multiplication by a germ identifies the graph rooted at that germ with the graph rooted at the unit at its range. We will use these observations to take limits of rooted graphs.

\subsection{Infinite tiles with at least three ends}\label{subsec:threeends}
Recall that two rays in a locally finite connected graph define the same \emph{end} if, after deleting any finite vertex set, their tails belong to the same connected component. The graph has at least $k$ ends if and only if the complement of some finite vertex set has at least $k$ infinite components.

Bondarenko, D'Angeli and Nagnibeda proved for groups defined by bounded automata that there are only finitely many tile graphs with more than two ends (see \cite[Proposition 3.17]{BDN17}). The following bound allows us to dispense with stationarity.

\begin{lemma}\label{lem:countcuts}
Let $T$ be a finite connected graph, and let $P$ be a subset of its vertices. Suppose that $C_1,\ldots,C_l$ are pairwise disjoint nonempty connected sets of vertices such that, for each $i$, at least three components of $T\setminus C_i$ meet $P$. Then
\[
 l\leq\max\{|P|-2,0\}.
\]
\end{lemma}
\begin{proof}
Contract each $C_i$ to a vertex $v_i$. Each of the other connected sets is contained in a component of $T\setminus C_i$, so their contraction does not destroy the separation of the boundary vertices by $v_i$. Choose a spanning tree of the contracted graph, and let $T'$ be its minimal subtree containing the images of $P$. For every $i$, the vertex $v_i$ belongs to $T'$ and has degree at least three there. Every leaf of $T'$ is the image of an element of $P$. If $l>0$, then $T'$ has at least three leaves, and the degree sum formula gives at most $|P|-2$ vertices of degree at least three. If $l=0$, then the bound is immediate.
\end{proof}

\begin{proposition}\label{prop:threeends}
There are at most $\max\{M-2,0\}$ distinct $\G$-orbits disjoint from $\Sigma$ whose graphs of germs have at least three ends.
\end{proposition}
\begin{proof}
Choose points $x_1,\ldots,x_l$ in distinct such orbits. By \subsecref{subsec:graphs}, the graph $\Gamma_{x_i}$ is exhausted by finite tiles. Choose a finite connected vertex set $C_i$ in this graph, containing the root, such that at least three components of $\Gamma_{x_i}\setminus C_i$ are infinite. For all sufficiently large $n$, the sets $C_i$, together with paths witnessing their connectedness, are contained in the corresponding embedded finite tiles of level $n$.

Identify each embedded finite tile with the corresponding finite tile at level $n$ by taking prefixes. If $C_i$ and $C_{i'}$ are represented in the same finite tile, then their images in it are disjoint for all sufficiently large $n$. Otherwise, since each $C_i$ is finite, there would be two fixed words $g,h$ and infinitely many $n$ with $\pi_n(gx_i)=\pi_n(hx_{i'})$, with $i\neq i'$. Then $gx_i=hx_{i'}$, contrary to the choice of distinct orbits.

Choose a ray in each of three infinite components of $\Gamma_{x_i}\setminus C_i$, starting at a vertex adjacent to $C_i$. For large $n$, these initial vertices are in the finite tile. Follow each ray up to the source vertex of its first noninternal edge at level $n$. Such an edge must occur because the tile is finite. The three paths so obtained lie in the tile outside $C_i$ and end at boundary vertices. They belong to distinct components of the complement of $C_i$ in the tile, since their images lie in distinct components of the full graph outside $C_i$.

Hence the images of these sets in each finite tile $\mathcal{T}$ satisfy Lemma~\ref{lem:countcuts} with $P=\partial \mathcal{T}$. By Lemma~\ref{lem:components},
\[
 l\leq\sum_{\mathcal{T}}\max\{|\partial \mathcal{T}|-2,0\}\leq\max\{M-2,0\}.
\]
Since this holds for every finite collection of distinct such orbits, the result follows.
\end{proof}

\begin{corollary}\label{cor:twoends}
Every graph of germs of $\Hh$ has at most two ends.
\end{corollary}
\begin{proof}
For each $y\in \mathcal{Y}$, the fiber $c^{-1}(y)$ is infinite. By Lemma~\ref{lem:orbitfiber}, its intersection with every $\G$-orbit is finite. Only finitely many orbits meet $\Sigma$. Hence we can choose infinitely many lifts of $y$ in distinct orbits disjoint from $\Sigma$. By \eqref{eq:graphiso}, all the graphs of germs at these points are isomorphic to the graph of germs of $\Hh$ at $y$. Proposition~\ref{prop:threeends} implies that this graph has at most two ends.
\end{proof}

\subsection{A graph of germs with two ends}\label{subsec:existtwo}
\begin{proposition}\label{prop:existtwo}
There exists a graph of germs of $\Hh$ with exactly two ends.
\end{proposition}
\begin{proof}
Choose a point $y\in \mathcal{Y}$ and a lift $x\in c^{-1}(y)$ whose orbit does not meet $\Sigma$. By \eqref{eq:graphiso}, the graph $\Gamma$ of germs at $y$ has an increasing exhaustion by finite connected tiles $\mathcal{T}_n$ with boundaries of cardinality at most $M$.

Adjoin to the vertex set of $\mathcal{T}_n$ every finite component of its complement in $\Gamma$, and denote the resulting finite connected set by $A_n$. There are only finitely many complementary components of a finite connected set in a locally finite connected graph. The boundary of $A_n$ in $\Gamma$
\[
 P_n'=\{v\in A_n:v\text{ is adjacent to a vertex outside }A_n\}
\]
has cardinality at most $|\partial \mathcal{T}_n|\leq M$. Every component of $\Gamma\setminus A_n$ is infinite.

Fix a vertex $o$ of $\Gamma$, and choose $b_n\in P_n'$ minimizing the distance to $o$. Since $\mathcal{T}_n$ exhausts $\Gamma$, $d(o,b_n)\to\infty$. A shortest path from $b_n$ to $o$ lies, except for $b_n$, in the interior of $A_n$: another boundary vertex closer to $o$ would contradict the choice of $b_n$. There is also an infinite ray from $b_n$ whose remaining vertices lie outside $A_n$, because $b_n$ is adjacent to an infinite component of the complement.

Root the graph at $b_n$, and use right multiplication to identify the rooted graph with the graph of germs at its range point. Passing to a subsequence, these points converge to some $y'\in \mathcal{Y}$. By Lemma~\ref{lem:Hausdorff}, the rooted labeled graphs converge locally to the graph $\Gamma'$ of germs at $y'$. By a diagonal subsequence, the sets of marked boundary vertices $P_n'$ converge on every finite rooted ball to a set $P'$ of at most $M$ vertices. We can also assume that the paths from $b_n$ to $o$ and the rays from $b_n$ into $\Gamma\setminus A_n$ converge on each bounded initial segment. They give two rays in $\Gamma'$, starting at its root, which avoid $P'$ except at the root.

Their tails lie in distinct components of $\Gamma'\setminus P'$. Indeed, a finite connecting path avoiding $P'$ would occur in all sufficiently deep graphs in the sequence, avoiding $P_n'$. It would join an interior vertex of $A_n$ to an exterior vertex without meeting $P_n'$, a contradiction.

Hence $\Gamma'$ has at least two ends, and by Corollary~\ref{cor:twoends}, it has exactly two ends.
\end{proof}

\section{Proof of Theorem~\ref{thm:A}}\label{sec:proof}

\subsection{Decompositions of geodesics}\label{subsec:geodesic}
Fix the factor map $c:\G^{(0)}\to \mathcal{Y}$ of \subsecref{subsec:germfactor}. By Proposition~\ref{prop:existtwo}, some graph of germs $\Gamma$ of $\Hh$ has exactly two ends. Fix a linear order on $S$.

There is an oriented bi-infinite geodesic $L=(\eta_t)_{t\in\mathbb Z}$ joining the two ends of $\Gamma$ such that every finite oriented segment has the lexicographically least label word among shortest paths with the same endpoints. To see this, take lexicographically least shortest paths between vertices tending to opposite ends. They meet a fixed finite separating set. Their first and last visits to this set are separated along the paths by a uniformly bounded number of edges, since the paths are geodesics. Centering at a vertex of the set and taking a subsequence, we obtain a bi-infinite geodesic. Its two rays go to opposite ends: before the first and after the last visits to the separating set, the chosen paths belong to the respective infinite components of the complement. Lexicographic minimality is inherited by segments and preserved under taking this limit.

Using right multiplication, assume that $\eta_0=1_y$ for some $y\in \mathcal{Y}$. Let $s_t\in S$ be the label of the edge from $\eta_t$ to $\eta_{t+1}$. Choose words $g_t$ so that
\[
 \eta_t=(g_t,y),\qquad g_0=1,\qquad g_{t+1}=s_tg_t.
\]
For any $x\in c^{-1}(y)$, the isomorphism \eqref{eq:graphiso} identifies the sequence of germs $(g_t,x)$ with $L$. By Lemmas~\ref{lem:infinite-fibers} and \ref{lem:orbitfiber}, infinitely many such lifts belong to orbits disjoint from $\Sigma$. We use these lifts below, so the graph of germs is an infinite tile.

Cut the lifted geodesic at position $t+1$ whenever the edge labeled by $s_t$ is noninternal at level $n$. Its set of \emph{cutting points} is
\[
 C_n(x)=\{t+1:g_tx\in Z_n(s_t)\}.
\]
The maximal \emph{internal segments} between cuts are finite, since a geodesic has no repeated vertices. Hence the set of cutting points is unbounded in both directions and defines a decomposition into finite intervals, each beginning at a cut.

Although these decompositions depend on the lift $x$, the intervals in every decomposition are indexed by positions on the same geodesic $L$ in $\Gamma$. Thus a bi-infinite sequence associated with $L$ can be decomposed into finite words using any of the lifts. To apply the infection lemma, we need two facts: the sets of cutting points of finitely many distinct lifts are pairwise disjoint at all sufficiently large levels, and the number of words needed for their decompositions can be bounded independently of the level.

\begin{lemma}\label{lem:disjointcuts}
Let $x_1,\ldots,x_l$ be distinct lifts of $y$ whose orbits are disjoint from $\Sigma$. For all sufficiently large $n$, the sets $C_n(x_1),\ldots,C_n(x_l)$ are pairwise disjoint.
\end{lemma}
\begin{proof}
Since $c$ is relatively distal, $\inf_{g\in G}d(gx_a,gx_b)>0$ for $a\neq b$. Suppose that for arbitrarily large $n$ there exist $a\neq b$, a word $g\in G$ and $s\in S$ such that $gx_a,gx_b\in Z_n(s)$. Passing to a subsequence, we can fix $a,b,s$ and assume that the corresponding points converge to $\xi,\xi'\in\Sigma(s)$. Since $c(gx_a)=c(gx_b)$, we have $c(\xi)=c(\xi')$. By the choice of $j$ in \subsecref{subsec:germfactor}, we have $\xi=\xi'$. This contradicts relative distality.

Thus for all sufficiently large $n$, no two of the chosen points have translates by the same $g$ in $Z_n(s)$, for any $g\in G$ and $s\in S$. Taking $g=g_t$ and $s=s_t$ proves the lemma.
\end{proof}

\begin{lemma}\label{lem:segments}
At a fixed level $n$, the internal segments in all these decompositions are represented by at most $M^2$ pairs consisting of a finite tile and an oriented labeled path in it.
\end{lemma}
\begin{proof}
Every such segment belongs to one finite tile $\mathcal{T}$, and its first and last vertices are boundary vertices $a,b$ of $\mathcal{T}$. (For the first vertex use the inverse of the preceding noninternal edge.) The segment must be the lexicographically least shortest internal path from $a$ to $b$. Any shorter path or lexicographically earlier shortest path inside the tile would also be a path in $\Gamma$ with the same endpoints, contradicting the choice of $L$. Thus the segment is determined by $\mathcal{T},a,b$, including the case of a single vertex when $a=b$. By Lemma~\ref{lem:components}, the number of such triples is bounded by
\[
 \sum_{\mathcal{T}}|\partial \mathcal{T}|^2\leq\left(\sum_{\mathcal{T}}|\partial \mathcal{T}|\right)^2\leq M^2,
\]
where the sum is over the finite tiles at level $n$.
\end{proof}

We use the infection lemma of Downarowicz and Maass in the form proved in \cite[Lemma 5.5]{BSTY19}. To apply that statement to a finite collection of words, take a morphism mapping a separate letter to each word of the collection. The decompositions are representations by this morphism, and their cutting points are the starting positions of the words.

\begin{lemma}[Infection lemma]\label{lem:infection}
Let $k\geq1$ be an integer. If a bi-infinite sequence has at least $2^{k-1}(k-1)+2$ decompositions into words from a collection of at most $k$ nonempty finite words, with pairwise disjoint sets of cutting points, then the sequence is periodic.
\end{lemma}

\subsection{Separating balls along the geodesic}\label{subsec:infection1}
Write $B_\Gamma(v,r)$ for the ball of radius $r$ about a vertex $v$ of $\Gamma$. Choose an integer $r\geq1$ such that $B_\Gamma(\eta_0,r)$ separates the two ends of $\Gamma$. Such an $r$ exists because some finite vertex set separates the ends. Define a bi-infinite sequence $\varepsilon$ by
\begin{equation}\label{eq:epsilon}
 \varepsilon_t=\begin{cases}
 1,&\text{if }\Gamma\setminus B_\Gamma(\eta_t,r)\text{ has two infinite components},\\
 0,&\text{otherwise}.
 \end{cases}
\end{equation}
Put $\Delta=2|S|$ and $Q_r=\sum_{h=0}^r\Delta^h$, so that $Q_r$ bounds the number of vertices in a radius-$r$ ball in every graph of germs or finite tile.

Whether a ball separates the two ends depends on the connectivity of the whole graph, not just on the finite tile containing its center. For a ball contained in the tile and disjoint from its boundary, we remove the internal edges and the vertices of the tile not in its boundary. We record how the boundary vertices are connected in the resulting graph and which components contain rays representing the two ends. Since the cardinalities of the boundaries are uniformly bounded, the number of possible words in the decompositions of $\varepsilon$ is also uniformly bounded.

\begin{lemma}\label{lem:dict1}
At each level $n$, all these decompositions of the geodesic induce decompositions of $\varepsilon$ into words from a single collection of cardinality at most
\begin{equation}\label{eq:dict1}
 A_r=M^2\,2^{M^2+2M+MQ_r}.
\end{equation}
\end{lemma}
\begin{proof}
Let $\mathcal{T}$ be a finite tile and identify its embedded copy in a lifted graph with a subgraph of $\Gamma$ via \eqref{eq:graphiso}. Put $P=\partial \mathcal{T}$. Let $\Gamma_{\mathcal{T}}$ be the graph obtained from $\Gamma$ by removing the vertices of $\mathcal{T}\setminus P$ and the internal edges of $\mathcal{T}$. In particular, noninternal edges between boundary vertices of $\mathcal{T}$ are retained. Every edge incident to a vertex of $\mathcal{T}\setminus P$ is internal, by the definition of $\partial \mathcal{T}$ and symmetry of $S$. Thus the graph $\Gamma$ is the union of $\mathcal{T}$ and $\Gamma_{\mathcal{T}}$, with intersection of vertex sets $P$.

Record the partition of $P$ induced by the connected components of $\Gamma_{\mathcal{T}}$. Fix an ordering of the two ends. For each end, mark the class of $P$ corresponding to the component containing a tail of a ray representing that end. The marked classes are well-defined, since distinct representatives of an end eventually belong to the same component of the complement of a finite tile. Every component of $\Gamma_{\mathcal{T}}$ containing a tail towards an end meets $P$, by connectedness of $\Gamma$. The two marked classes may coincide. Since $|P|\leq M$, the number of possible partitions with the two marks is at most $2^{M^2+2M}$.

Suppose that $v\in \mathcal{T}$ is at distance greater than $r$ from $P$ in the graph $\mathcal{T}$. Then $B_\Gamma(v,r)$ is contained in $\mathcal{T}\setminus P$ and is determined by $\mathcal{T}$, since a path leaving $\mathcal{T}$ must pass through $P$. Delete this ball from $\mathcal{T}$, and connect all pairs of boundary vertices which are in the same class of the partition. The two ends are separated by $B_\Gamma(v,r)$ if and only if the two marked classes are in distinct components of the resulting finite graph. Indeed, every portion of a path in $\Gamma_{\mathcal{T}}$ between boundary vertices can be replaced by a connection within one class, and, conversely, every such connection can be realized by a path in $\Gamma_{\mathcal{T}}$.

Thus the finite tile, its ordered pair of boundary endpoints, and the partition of $P$ with its two marks determine all symbols along the segment at distance greater than $r$ from $P$ in $\mathcal{T}$. At most $|P|Q_r\leq MQ_r$ vertices of the tile are at distance at most $r$ from $P$ in $\mathcal{T}$. The segment has no repeated vertices, so we need to record separately at most $MQ_r$ binary symbols.

For each of the at most $M^2$ choices in Lemma~\ref{lem:segments}, there are at most $2^{M^2+2M+MQ_r}$ possible words. This proves \eqref{eq:dict1}.
\end{proof}

\begin{proposition}\label{prop:period1}
The sequence $\varepsilon$ is periodic. In particular, the positions $t$ at which $B_\Gamma(\eta_t,r)$ separates the two ends occur with bounded gaps.
\end{proposition}
\begin{proof}
Choose $2^{A_r-1}(A_r-1)+2$ distinct lifts of $y$ from orbits disjoint from $\Sigma$. At a sufficiently large common level $n$, the sets of cutting points of their decompositions are pairwise disjoint by Lemma~\ref{lem:disjointcuts}. Lemma~\ref{lem:dict1} bounds the size of the collection of words in these decompositions by $A_r$, so Lemma~\ref{lem:infection} gives periodicity. Since $\varepsilon_0=1$, the positions at which $\varepsilon_t=1$ occur with bounded gaps.
\end{proof}

\subsection{Distance to the geodesic}\label{subsec:distance}
We use periodicity of $\varepsilon$ to obtain a bound on the distance from the vertices of $\Gamma$ to $L$.

\begin{lemma}\label{lem:finite-components}
For every $R\geq0$, there is an integer $F_R$ such that, if the complement of the ball of radius $R$ about a vertex of a graph of germs of $\Hh$ has two infinite components, then all finite components of that complement have at most $F_R$ vertices.
\end{lemma}
\begin{proof}
Otherwise, there is a sequence of such rooted graphs in which the complements of the balls have two infinite components and finite components of cardinalities tending to infinity. Choose a ray in each infinite component, starting next to the ball. Since degrees are uniformly bounded, we can also choose simple paths of lengths tending to infinity in the large finite components, starting next to the ball.

By right multiplication, we can take the centers of the balls to be unit germs. Compactness of $\mathcal{Y}$ gives a convergent sequence of centers after passing to a subsequence. By Lemma~\ref{lem:Hausdorff} and the local convergence observation following it, the rooted labeled graphs converge locally to a graph of germs of $\Hh$. Passing to a further subsequence, the three paths converge to rays in the complement of its radius-$R$ ball. They belong to three distinct components, since a finite path joining two of them and avoiding the ball would occur in the approximating graphs. This contradicts Corollary~\ref{cor:twoends}.
\end{proof}

\begin{proposition}\label{prop:distance}
There is a nonnegative integer $D_0$ such that $d_\Gamma(v,L)\leq D_0$ for every vertex $v$ of $\Gamma$.
\end{proposition}
\begin{proof}
Fix a vertex $v$ and a nearest vertex $\eta_t$ on $L$. By Proposition~\ref{prop:period1}, we can choose integers $a,b$ satisfying
\[
 2r<t-a\leq J,\qquad 2r<b-t\leq J,
\]
with $\varepsilon_a=\varepsilon_b=1$, where $J$ is independent of $t$. Put $R_0=J+r$. The balls about $\eta_a,\eta_b$ of radius $r$ are contained in $B_\Gamma(\eta_t,R_0)$, so this larger ball also separates the two ends. The tails of $L$ in the two directions belong to its two infinite complementary components.

Suppose that $v$ belongs to the component of the complement of the larger ball containing the positive end of $L$. Since $B_\Gamma(\eta_b,r)$ separates the two ends, $\eta_t$ belongs to its negative infinite complementary component: the geodesic ray from $\eta_t$ in the negative direction avoids the ball. Therefore every path from $v$ to $\eta_t$ meets $B_\Gamma(\eta_b,r)$. Let $w$ be a vertex of a shortest such path lying in the ball. Since $L$ is a geodesic,
\[
 d_\Gamma(w,\eta_t)\geq b-t-r>r\geq d_\Gamma(w,\eta_b).
\]
Consequently,
\[
 d_\Gamma(v,\eta_b)\leq d_\Gamma(v,w)+d_\Gamma(w,\eta_b)
 <d_\Gamma(v,\eta_t),
\]
contrary to the choice of $\eta_t$. The same argument excludes the component containing the negative end. By Corollary~\ref{cor:twoends}, there are no other infinite components of the complement of the larger ball.

Hence $v$ either belongs to the larger ball or to a finite component of its complement. By Lemma~\ref{lem:finite-components}, such a component contains at most $F_{R_0}$ vertices. Since every component of the complement is adjacent to the ball, we obtain $d_\Gamma(v,\eta_t)\leq R_0+F_{R_0}$. Taking $D_0=R_0+F_{R_0}$ proves the result.
\end{proof}

\subsection{Periodicity of labeled neighborhoods}\label{subsec:infection2}
Let $\Pn$ be the expansive clopen partition of $\mathcal{Y}=\mathcal{X}_j$ given by evaluation at the identity. Color a vertex $\eta$ of $\Gamma$ by the atom of $\Pn$ containing $\ran(\eta)$, and denote its color by $\kappa(\eta)$. Fix an integer $R\geq 3D_0+1$.

For each $t\in\mathbb Z$, let $\omega_t$ denote the isomorphism type of the rooted labeled and colored ball $B_\Gamma(\eta_t,R)$, in which the vertices
\[
 \eta_{t+h},\qquad -R\leq h\leq R,
\]
are distinguished by the indices $h$. These types form a finite alphabet $\mathcal A$, because the degree bound, radius, and sets of labels and colors are finite.

\begin{lemma}\label{lem:dict2}
At each level $n\geq j$, all these decompositions of the geodesic induce decompositions of $\omega$ into words from a single collection of cardinality at most
\begin{equation}\label{eq:dict2}
 A'=M^2|\mathcal A|^{MQ_R}.
\end{equation}
\end{lemma}
\begin{proof}
Consider an internal segment in an embedded copy of a finite tile $\mathcal{T}$ in $\Gamma$. At a vertex of the segment at distance greater than $R$ from $\partial \mathcal{T}$ in $\mathcal{T}$, the entire ball of radius $R$ in $\Gamma$, including all labeled edges between its vertices, is contained in $\mathcal{T}$ and is disjoint from $\partial \mathcal{T}$. It is determined by the labeled finite tile. Since $n\geq j$, the vertex colors are also determined by the prefixes of the vertices. Furthermore, the distinguished vertices of the geodesic within this ball all belong to the same internal segment and are determined by that segment. Thus the tile and the ordered boundary endpoints of the segment determine the symbols at these positions. There are at most $MQ_R$ remaining positions, at distance at most $R$ from $\partial \mathcal{T}$ in $\mathcal{T}$. Their symbols have at most $|\mathcal A|^{MQ_R}$ possible assignments. Lemma~\ref{lem:segments} now gives \eqref{eq:dict2}.
\end{proof}

\begin{proposition}\label{prop:period2}
The sequence $\omega$ is periodic.
\end{proposition}
\begin{proof}
Choose $2^{A'-1}(A'-1)+2$ distinct lifts of $y$ from orbits disjoint from $\Sigma$. By Lemma~\ref{lem:disjointcuts}, their sets of cutting points are pairwise disjoint at every sufficiently large level. By Lemma~\ref{lem:dict2}, all their decompositions of $\omega$ at that level use at most $A'$ different words. It follows from Lemma~\ref{lem:infection} that $\omega$ is periodic.
\end{proof}

\subsection{Periodicity of the graph}\label{subsec:periodgraph}
Let $q\geq1$ be a period of $\omega$. For each $t\in\mathbb Z$, there exists a rooted label- and color-preserving isomorphism
\[
 f_t:B_\Gamma(\eta_t,R)\longrightarrow B_\Gamma(\eta_{t+q},R)
\]
satisfying
\begin{equation}\label{eq:marked}
 f_t(\eta_{t+h})=\eta_{t+q+h}\qquad(-R\leq h\leq R).
\end{equation}
Such a rooted labeled isomorphism is unique, since a path starting at its root is determined by its word of labels and every vertex of the ball can be reached by such a path contained in the ball.

\begin{proposition}\label{prop:translation}
There is a label- and color-preserving automorphism $\Phi$ of $\Gamma$ such that $\Phi(\eta_t)=\eta_{t+q}$ for every $t\in\mathbb Z$.
\end{proposition}
\begin{proof}
For a vertex $v\in\Gamma$, choose $t$ with $d_\Gamma(v,\eta_t)\leq D_0$ (see Proposition~\ref{prop:distance}), and put $\Phi(v)=f_t(v)$.

If $d_\Gamma(v,\eta_u)\leq D_0$ as well, then $|t-u|\leq 2D_0$, since $L$ is a geodesic. A shortest path from $\eta_u$ to $v$ lies in both $B_\Gamma(\eta_u,R)$ and $B_\Gamma(\eta_t,R)$: its vertices lie at distance at most $3D_0$ from $\eta_t$. By \eqref{eq:marked}, both $f_t$ and $f_u$ map $\eta_u$ to $\eta_{u+q}$. The path labels determine its image, so $f_t(v)=f_u(v)$. Hence $\Phi$ is well-defined.

Suppose now that there is an edge from $v$ to $w$ labeled by $s$. Choose $t,u$ with $d_\Gamma(v,\eta_t)\leq D_0$ and $d_\Gamma(w,\eta_u)\leq D_0$. Then $|t-u|\leq 2D_0+1$. As $R\geq3D_0+1$, a shortest path from $\eta_u$ to $w$ lies in both balls. Using the same argument with path labels, we obtain $f_t(w)=f_u(w)$. Since the edge from $v$ to $w$ is in $B_\Gamma(\eta_t,R)$, its image is an edge from $\Phi(v)$ to $\Phi(w)$ labeled by $s$.

The map $\Phi$ also preserves colors. Applying the same construction to the period $-q$ gives the inverse of $\Phi$: if $d_\Gamma(v,\eta_t)\leq D_0$, then $d_\Gamma(f_t(v),\eta_{t+q})\leq D_0$, and the rooted labeled isomorphism for the opposite shift is $f_t^{-1}$, by uniqueness. Thus $\Phi$ is an automorphism with the required action on $L$.
\end{proof}

\begin{proof}[Proof of Theorem~\ref{thm:A}]
Suppose that $\G$ satisfies \eqref{eq:activity-partial} and is neither expansive nor equicontinuous. Take $\Gamma$, $L$, and $\Phi$ as constructed above.

Write $g\eta=(g,\ran(\eta))\eta$ for $g\in G$, and denote by $|g|_S$ its word length with respect to $S$. Since $\Phi$ preserves labels and colors,
\[
 \Phi(g\eta)=g\Phi(\eta),\qquad \kappa(g\eta)=\kappa(g\Phi(\eta)).
\]
It follows that $\ran(\eta)$ and $\ran(\Phi(\eta))$ have the same observations under $G$ with respect to $\Pn$. As $\Pn$ is expansive for the action on $\mathcal{Y}$,
\[
 \ran(\eta)=\ran(\Phi(\eta)).
\]
In particular, $\ran(\eta_{t+q})=\ran(\eta_t)$ for every $t\in\mathbb Z$. By Proposition~\ref{prop:distance}, every vertex of $\Gamma$ is within distance $D_0$ of some $\eta_t$. Therefore
\[
 \ran(\Gamma)\subseteq
 \{g\ran(\eta_t):|g|_S\leq D_0,\ 0\leq t<q\}.
\]
This is a finite set containing the $G$-orbit $\ran(\Gamma)$, contrary to the minimality and infinitude of $\mathcal{Y}$.
\end{proof}

\section{Consequences of Theorem~\ref{thm:A}}\label{sec:consequences}

Let $\mathsf D(\B)$ be the \emph{dimension group} of $\B$, given by the ordered direct limit of the groups $\mathbb Z^{V_n(\B)}$ under the incidence maps, with the order unit given by the basis vector of the initial vertex.

\begin{corollary}\label{cor:dimension}
Let $\G$ satisfy the hypotheses of Theorem~\ref{thm:A}, and let $\B$ be a Bratteli diagram such that $\G^{(0)}=\Omega(\B)$ and $\TB$ is an open subgroupoid of $\G$. If $\mathsf D(\B)$ is finitely generated as an abelian group, then $\G$ is expansive.
\end{corollary}
\begin{proof}
Suppose that $\G$ is equicontinuous, and let $G\leq\F(\G)$ be a finitely generated realization as in Lemma~\ref{lem:realize}. By equicontinuity, choose a refining sequence of finite $G$-invariant clopen partitions generating the topology of $\G^{(0)}$. Minimality implies transitivity on the atoms of each partition, so every atom of a partition contains the same number of atoms of the next partition. The uniform measures on the finite sets of atoms are compatible and define a $G$-invariant probability measure $\mu$ on $\G^{(0)}$.

Every clopen subset of $\G^{(0)}$ is a union of atoms of some partition and hence has rational measure. Since compact-open bisections of $\G$ are locally represented by elements of $G$, the measure $\mu$ is invariant under $\G$ and, in particular, under $\TB$. Thus $\mu([p])$ for $p\in \Omega_n(\B,v)$ depends only on $v$. Since each cylinder is the disjoint union of the cylinders obtained by extending its prefix by one edge, assigning $\mu([p])$ to the basis vector of $v$ is compatible with the incidence maps and defines a normalized state $\tau:\mathsf D(\B)\to\mathbb Q$.

If $\mathsf D(\B)$ is finitely generated, then $\tau(\mathsf D(\B))$ is contained in $N^{-1}\mathbb Z$ for some positive integer $N$. On the other hand, the measure of every clopen set belongs to $\tau(\mathsf D(\B))$, since the set is a finite disjoint union of cylinders. The numbers of atoms of the invariant partitions are unbounded, so these measures take arbitrarily small positive values, a contradiction. By Theorem~\ref{thm:A}, $\G$ is expansive.
\end{proof}

In particular, Corollary~\ref{cor:dimension} applies when the incidence matrices of $\B$ are square and unimodular from some level onward.

Note that finite rank of the dimension group does not suffice: the ternary adding machine has dimension group $\mathbb Z[1/3]$, which has rank one but is not finitely generated. On the diagram with one vertex and three edges at each level, every prefix replacement is a restriction of a power of the adding machine. The adding machine and its inverse have one noninternal prefix each at every level, and both preserve the cylinder partitions. Hence its groupoid is of bounded type and is equicontinuous.

Consider the group $G_0=\langle a,b,c\rangle$ acting on $\Omega(\B_w)$ as in \cite[Subsection 6.1]{Kua25}, where $w$ is a left-infinite sequence of $1$ and $3$ in which the subword $33$ does not occur and $3$ occurs infinitely often with bounded gaps. Let $\G_w$ be the groupoid of germs of this action. If necessary, adjoin an initial vertex with one edge to each original initial vertex. The incidence matrices, except at the initial level, are of the form
\[
 \begin{pmatrix}1&1\\1&0\end{pmatrix}\qquad\text{or}\qquad
 \begin{pmatrix}3&1\\1&0\end{pmatrix}.
\]
Both matrices have determinant $-1$, so $\mathsf D(\B_w)\cong\mathbb Z^2$. Since the product of any two such matrices has positive entries, $\B_w$ is simple and its path space is a Cantor space.

Let $S=\{a,b,c,c^{-1}\}$ be the symmetric generating set of $G_0$. For each $v\in V_n(\B_w)$, the graph of internal edges on $\Omega_n(\B_w,v)$ labeled by $S$ is connected. Thus every prefix replacement between paths ending at the same vertex is a restriction of an element of $G_0$, so $\mathfrak T_{\B_w}$ is an open subgroupoid of $\G_w$. Simplicity of $\B_w$ gives minimality. If a prefix is not internal with respect to some $s\in S$, then it is a boundary vertex of a tile in the construction. The numbers of these boundary vertices, as well as the numbers of vertices and edges of $\B_w$ at each level, are uniformly bounded. Hence $\G_w$ is of bounded type and, by Corollary~\ref{cor:dimension}, is expansive.

The generator $c$ fixes its persistent boundary point $\delta$. Since $3$ occurs infinitely often in $w$, the connectors labeled by $c$ in \cite[equations (17) and (18)]{Kua25} contain vertices extending arbitrarily long prefixes of $\delta$. Thus $c$ acts nontrivially in every neighborhood of $\delta$, and $\G_w$ is not principal, since $(c,\delta)$ is a nontrivial germ with source and range $\delta$.

\begin{corollary}\label{cor:residual}
Let $\G$ satisfy the hypotheses of Theorem~\ref{thm:A}, and let $G\leq\F(\G)$ be a finitely generated realization of $\G$. If $G$ is not residually finite, then $\G$ is expansive.
\end{corollary}
\begin{proof}
Suppose that $\G$ is equicontinuous. We use the standard argument that a faithful equicontinuous action on a Cantor space gives residual finiteness. For every nontrivial $g\in G$, there is a point $x\in \G^{(0)}$ such that $gx\neq x$. Choose a finite clopen partition separating $x$ and $gx$. By equicontinuity, it has a finite $G$-invariant refinement. The action on the atoms of the refinement gives a finite permutation representation in which $g$ has nontrivial image. Thus $G$ is residually finite, and the conclusion follows from Theorem~\ref{thm:A}.
\end{proof}

\subsection*{AI disclosure}
ChatGPT (OpenAI) was used for mathematical discussions, literature search, and argument checks. Claude (Anthropic) was used for reviews of the literature, novelty, exposition, and argument checks. The author is responsible for the mathematical content and the final text.

\begingroup
\small

\endgroup
\end{document}